\documentclass[11pt,a4paper,twoside]{article}
\usepackage[T1]{fontenc}
\usepackage[a4paper,hmargin=26.5mm,top=26mm,bottom=25mm,
            headheight=14pt,headsep=11mm,footskip=12mm]{geometry}
\usepackage{amsmath,amssymb,amsthm}
\usepackage{newtxtext,newtxmath,microtype}
\usepackage{enumitem,fancyhdr,titlesec,needspace}
\usepackage[hidelinks]{hyperref}
\hypersetup{
  pdftitle={Nonabelian free pro-p groups are not linear of degree two},
  pdfauthor={Alexander Lubotzky and Mark Shusterman},
  pdfsubject={Parafree groups and two-dimensional representations over commutative rings},
  pdfkeywords={free pro-p group, parafree group, pro-p identity, linearity}}
\DeclareMathOperator{\tr}{tr}
\DeclareMathOperator{\diag}{diag}
\newcommand{\GL}{\mathrm{GL}}
\newcommand{\SL}{\mathrm{SL}}
\newcommand{\C}{\mathbb C}
\newcommand{\Z}{\mathbb Z}
\newcommand{\F}{\mathbb F}
\newcommand{\Q}{\mathbb Q}
\newcommand{\eps}{\varepsilon}
\newcommand{\Fp}[1]{\widehat F_{#1}(p)}
\newcommand{\series}[1]{[\![#1]\!]}
\newcommand{\step}[1]{\par\medskip\noindent\textbf{#1.}\enspace}
\newtheorem{conjecture}{Conjecture}
\newtheorem{theorem}[conjecture]{Theorem}
\newtheorem{corollary}[conjecture]{Corollary}
\newtheorem{proposition}[conjecture]{Proposition}
\newtheorem{lemma}[conjecture]{Lemma}
\titleformat{\section}{\large\bfseries\centering}{\thesection.}{.45em}{}
\titlespacing*{\section}{0pt}{3ex plus .5ex minus .5ex}{1.4ex}
\begin{document}
\setlength{\abovedisplayskip}{7pt plus 2pt minus 2pt}
\setlength{\belowdisplayskip}{7pt plus 2pt minus 2pt}
\setlength{\belowdisplayshortskip}{5pt plus 2pt minus 2pt}
\thispagestyle{plain}
\begin{center}
  {\LARGE\bfseries Nonabelian free pro-\(p\) groups\\[.15em]
   are not linear of degree two\par}
  \vspace{1.35em}
  {\large Alexander Lubotzky \qquad Mark Shusterman\par}
  \vspace{.4em}
  {\itshape Department of Mathematics, Weizmann Institute of Science, Rehovot, Israel\par}
\end{center}

\begin{abstract}
For every prime \(p\) and every commutative ring \(R\) with identity,
a nonabelian free pro-\(p\) group admits no faithful two-dimensional
representation over \(R\), even as an abstract group. We prove this by
constructing a finitely generated parafree group of rank two which
does not embed in \(\GL_2(R)\) for any such \(R\). In fact, for each
\(d\geq2\) there is a nonidentity element of the free pro-\(p\) group
of rank \(d\) killed by every abstract homomorphism to \(\GL_2(R)\)
as \(R\) varies. For continuous homomorphisms over pro-\(p\) rings
we give an explicit pro-\(p\) identity by a recursion independent of \(p\).
\end{abstract}

\section{Introduction}

The Amitsur--Levitzki theorem \cite{AL} asserts that, for every \(n\geq 1\),
the standard polynomial of degree \(2n\) vanishes on \(n\times n\) matrices
over any commutative ring \(R\). Thus, for \(A_1,\ldots,A_{2n}\in M_n(R)\),
\[
  \sum_{\sigma\in S_{2n}}\operatorname{sgn}(\sigma)\,
     A_{\sigma(1)}\cdots A_{\sigma(2n)}=0.
\]
This theorem was one of the starting points of the theory of rings with
polynomial identities. For linear groups, an analogous assertion about
ordinary group identities fails already in degree two. Indeed, the matrices
\[
  \begin{pmatrix}1&2\\0&1\end{pmatrix}
  \quad\text{and}\quad
  \begin{pmatrix}1&0\\2&1\end{pmatrix}
\]
generate a free subgroup of rank two in \(\SL_2(\Z)\) by a theorem of
Sanov \cite{S}. Hence no nontrivial finite word is an identity of
\(\GL_n(\Z)\) for \(n\geq 2\).

One can ask for an analogue in the category of pro-\(p\) groups.
Fix a prime \(p\). Write \(F_d\) for the free group on \(d\) generators,
\(\widehat F_d\) for its profinite completion and \(\Fp d\) for its
pro-\(p\) completion. We call elements of these groups \emph{finite
words}, \emph{profinite words} and \emph{pro-\(p\) words}, respectively.
The natural projection \(\widehat F_d\to\Fp d\) sends each finite word
to itself. By a \emph{pro-\(p\) ring} we mean an inverse limit of finite
commutative unital rings of \(p\)-power order. We give
\(\GL_n(R)\) the topology induced by \(R\). A \emph{pro-\(p\) identity}
in \(d\) variables for \(\GL_n(R)\) is an element \(1\ne w\in\Fp d\)
such that
\[
  \rho(w)=I\qquad\text{for every continuous homomorphism }
  \rho\colon\Fp d\longrightarrow\GL_n(R).
\]
In other words, the identity holds in every closed pro-\(p\) subgroup of
\(\GL_n(R)\). This leads to the following conjecture, closely related to a question
of Zubkov and Remeslennikov \cite[Problem~14.42]{K}. They ask whether
a free pro-\(p\) group admits a continuous faithful representation
over some commutative profinite ring with identity. See also
Lubotzky and Shalev \cite[Conjecture~3.8]{LS} and the discussion
in \cite[Section~6]{JZ}.

\begin{conjecture}\label{conj:law}
For every \(n\geq 1\) and \(d\geq 2\), there is a pro-\(p\) identity in
\(d\) variables common to \(\GL_n(R)\) for all pro-\(p\) rings \(R\).
\end{conjecture}

In fact, any pro-\(p\) identity for \(\GL_n(\Z_p)\) works for every
pro-\(p\) ring \(R\). The argument by specialization of generic matrices in
Section~\ref{sec:prelim} also gives the following equivalent formulation
of Conjecture~\ref{conj:law}.

\begin{conjecture}\label{conj:power}
For every \(n\geq 1\), \(d\geq 2\) and \(k\geq 0\), there is no
continuous embedding
\[
   \Fp d\hookrightarrow
   \GL_n\bigl(\Z_p\series{t_1,\ldots,t_k}\bigr).
\]
\end{conjecture}

If we forget the topology, the ring \(\Z_p\series{t_1,\ldots,t_k}\)
embeds in \(\C\). Indeed, its fraction field has characteristic zero
and cardinality at most that of the continuum. A transcendence basis
over \(\Q\) can therefore be mapped into a transcendence basis of
\(\C\) over \(\Q\), and the embedding extends since \(\C\) is
algebraically closed. This suggests the following stronger conjecture
about abstract groups. Zubkov \cite[Problem~14.40]{K} asks whether
a free pro-\(p\) group embeds as an abstract group in \(\GL_n(R)\)
for some \(n\) and some commutative ring \(R\) with identity.
See also \cite[Section~6]{JZ}.

\begin{conjecture}\label{conj:abstract}
For every \(n\geq 1\) and \(d\geq 2\), the group \(\Fp d\) does not
embed as an abstract group in \(\GL_n(\C)\).
\end{conjecture}

\step{The parafree approach}
To rule out a faithful representation of \(\Fp d\) of degree \(n\),
it suffices to find a finitely generated subgroup which has no such
representation. Parafree groups allow us to look for a single group
that works for every prime \(p\).

Recall that a group \(G\) is \emph{parafree of rank \(r\)} if it is residually nilpotent and
\[
  G/\gamma_jG\cong F_r/\gamma_jF_r\qquad(j\geq 1),
\]
where \(\gamma_1G=G\) and \(\gamma_{j+1}G=[G,\gamma_jG]\).
Thus \(r\) is the rank of the free abelian group \(G/[G,G]\), which can
be smaller than the number of generators needed for \(G\).
Baumslag introduced parafree groups \cite{B67} and asked whether
every parafree group is linear \cite[Question~8]{B}. Zubkov asked
whether every parafree group admits a faithful representation over
some commutative ring with identity \cite[Problem~14.41]{K}.
A single nonlinear finitely generated parafree group would settle
the following conjecture for all \(n\) at once.

\begin{conjecture}\label{conj:para}
For every \(n\geq 1\), there exists a finitely generated parafree group
which does not embed in \(\GL_n(\C)\).
\end{conjecture}

Alan Reid has conjectured, in particular, that every finitely generated
parafree group is hyperbolic and virtually compact special
\cite[Conjecture~4]{Reid}.
For one-relator parafree groups, Linton proved hyperbolicity and
virtual specialness \cite[Corollary~7.4]{Linton}.
A virtually compact special group is linear over \(\C\) by Haglund
and Wise \cite[Theorem~4.4 and Lemma~4.5]{HW}. Thus, if Reid's conjecture holds,
the group in Conjecture~\ref{conj:para} must depend on \(n\). Indeed,
once \(G\) embeds in \(\GL_m(\C)\), adjoining a trivial summand gives
an embedding in \(\GL_n(\C)\) for every \(n\geq m\). Taken together,
the two conjectures predict that the least degree of a faithful complex
representation of a finitely generated parafree group is always finite
but is unbounded as the group varies.

Random groups exhibit precisely this behavior. Fix \(m\geq 2\)
generators and a density \(0<\alpha<1/6\) in Gromov's density model.
As the relator length tends to infinity, the probability that the group
is infinite and virtually compact special tends to one
\cite{Agol,OW}. Yet Kozma and Lubotzky \cite[Theorem~1]{KL} proved that
for each fixed \(n\), with probability tending to one, every representation
of degree \(n\) over any field has image of order at most two. Thus,
for each \(n\), the least faithful complex degree is finite and exceeds
\(n\) with probability tending to one. For a parafree group of positive
rank, even a one-dimensional character can have infinite image, since
the group maps onto \(\Z\). The parallel concerns the degree required
for \emph{faithfulness}.

Every finitely generated parafree group of rank \(r\) embeds in its
pro-\(p\) completion, which is isomorphic to \(\Fp r\).
Moreover, every nonabelian free pro-\(p\) group contains a copy of
\(\Fp r\) for each finite \(r\). Thus, for each fixed \(n\), we have
\[
  \text{Conjecture~\ref{conj:para}}\ \Longrightarrow\
  \text{Conjecture~\ref{conj:abstract}}\ \Longrightarrow\
  \text{Conjecture~\ref{conj:power}}\ \Longleftrightarrow\
  \text{Conjecture~\ref{conj:law}}.
\]
We prove Conjecture~\ref{conj:para} for \(n=2\) with a group of rank two.

\begin{theorem}\label{thm:main}
There exists a finitely generated parafree group of rank two which
does not embed in \(\GL_2(\C)\).
\end{theorem}

\begin{corollary}\label{cor:main}
For every prime \(p\), no nonabelian free pro-\(p\) group embeds in
\(\GL_2(\C)\), even as an abstract group. Moreover, for every \(d\geq 2\)
there exists \(1\ne w\in\Fp d\) which is a pro-\(p\) identity for
\(\GL_2(R)\) for every pro-\(p\) ring \(R\).
\end{corollary}

In Section~\ref{sec:rings}, Theorem~\ref{thm:rings} and
Corollary~\ref{cor:rings} extend both nonembedding results to arbitrary
commutative rings with identity. Moreover, we can choose \(w\) in
Corollary~\ref{cor:main} so that every abstract homomorphism
\(\Fp d\to\GL_2(R)\) kills it, even as \(R\) ranges over all such rings.

The word \(w\) in Corollary~\ref{cor:main} cannot be a finite word.
Indeed, the \(p\)-th powers of
Sanov's two matrices still generate a free group of rank two and both
belong to the pro-\(p\) group
\[
  \ker\bigl(\GL_2(\Z_p)\longrightarrow\GL_2(\F_p)\bigr).
\]
The kernel therefore contains a free abstract subgroup of rank \(d\).
Mapping a free pro-\(p\) basis of \(\Fp d\) to a free basis of that
subgroup gives a continuous homomorphism which is injective on \(F_d\).

\Needspace{14\baselineskip}
\step{A law independent of \(p\)}
The proof of Corollary~\ref{cor:main} in Section~\ref{sec:prelim}
leaves the choice of \(w\) open. From the proof of Theorem~\ref{thm:main}
we obtain a single sequence of finite words, independent of \(p\),
which gives the identity for every prime.

\begin{corollary}[of the proof of Theorem~\ref{thm:main}]\label{cor:recursive}
Let \(F_2\) be free on \(x,y\). Write \(\phi(z)=yzy^{-1}\) and put
\[
  f(z)=z\,\phi(z)^{-1}\phi^3(z),\qquad
  g(z)=z\,\phi^2(z)^{-1}\phi^3(z).
\]
For \(\eps=\pm1\) and \(k\geq0\) define finite words in \(F_2\) by
\begin{equation}\label{eq:recursion}
  z_{\eps,0}=1,\qquad
  z_{\eps,k+1}=z_{\eps,k}\,f(z_{\eps,k})^{-1}x^\eps,\qquad
  w_k=g(z_{1,k})\,g(z_{-1,k}).
\end{equation}
For every prime \(p\), the same sequence \((w_k)\) converges in
\(\Fp 2\) to a nontrivial pro-\(p\) word \(w_p\) which is an identity
for \(\GL_2(R)\) over every pro-\(p\) ring \(R\). Moreover, the
subsequence \((w_{m!})\) converges in \(\widehat F_2\) to a single
profinite word \(w\) whose image in \(\Fp 2\) is \(w_p\) for every \(p\).
\end{corollary}

\step{Earlier work}
Zubkov \cite{Z} proved Conjecture~\ref{conj:power} in degree two for
odd \(p\). For \(p=2\), Ben-Ezra and Zelmanov \cite[Theorem~1.2]{BZ}
proved a uniform pro-\(2\) identity for the first congruence subgroups
in degree two over complete Noetherian local rings of characteristic
two with finite residue field. Corollary~\ref{cor:main} includes the
mixed characteristic case \(R=\Z_2\series{t_1,\ldots,t_k}\).

In arbitrary degree, Barnea and Larsen \cite{BL}
ruled out continuous embeddings into \(\GL_n(K)\) for every
nonarchimedean local field \(K\), in particular over the rings
\(\Z_p\) and \(\F_p\series{t}\). At Oberwolfach in 2003, Zelmanov
\cite[p.~3]{Ze} announced that for each \(n\) there is a bound
\(p_0(n)\), depending only on \(n\), such that
Conjecture~\ref{conj:power} holds in degree \(n\) for every prime
\(p>p_0(n)\). See also \cite{Ze05} and
\cite[Theorem~2.3.5(1)]{Ze16}.

We do not know how to prove Conjecture~\ref{conj:para} in general.
In a forthcoming paper we plan to give a different proof of
Conjectures~\ref{conj:law} and~\ref{conj:power} in all degrees,
also obtained with the help of AI.

\step{The role of AI}
The idea of attacking the abstract embedding problem through
parafree groups is ours.
We obtained the proof of Theorem~\ref{thm:main} and the recursion
in Corollary~\ref{cor:recursive} in discussions with ChatGPT.
These discussions also led to the extension to arbitrary commutative
rings in Section~\ref{sec:rings}.

\step{Organization}
In Section~\ref{sec:prelim} we justify the implications between the
four conjectures and deduce Corollary~\ref{cor:main} from
Theorem~\ref{thm:main}. In Section~\ref{sec:proof} we construct the
parafree group and prove Theorem~\ref{thm:main}. In Section~\ref{sec:recursion}
we deduce Corollary~\ref{cor:recursive} from the two edges at the root
of the tree used in the proof. Section~\ref{sec:rings} treats
representations over arbitrary commutative rings and explains why
the group we construct is finitely presented.

\step{Acknowledgments}
Lubotzky was supported by the European Research Council (ERC) under the
European Union's Horizon 2020 (N.~882751).
Mark Shusterman is supported by the European Union (ERC, Function Fields,
101161909) and is the Dr.~A.~Edward Friedmann Career Development Chair
in Mathematics.

Funded by the European Union. Views and opinions expressed are however
those of the authors only and do not necessarily reflect those of the
European Union or the European Research Council Executive Agency.
Neither the European Union nor the granting authority can be held
responsible for them.

The work was supported in part by a grant of access to OpenAI models
through the ChatGPT for Academic Researchers Program.

\Needspace{10\baselineskip}
\section{Preliminaries}\label{sec:prelim}

\begin{lemma}\label{lem:completion}
Let \(G\) be a finitely generated parafree group of rank \(r\).
For every prime \(p\) the canonical map from \(G\) to its pro-\(p\)
completion is injective, and this completion is free pro-\(p\) of rank \(r\).
\end{lemma}

\begin{proof}
We recall the argument (see also \cite[Section~3]{JZ}).
Each \(G/\gamma_jG\) is free nilpotent of finite rank and hence is
torsion-free and residually \(p\). Indeed, a finitely generated torsion-free
nilpotent group embeds in a group of upper unitriangular matrices over
\(\Z\), where reduction modulo powers of \(p\) separates points.
Since \(\bigcap_j\gamma_jG=1\), the group \(G\) is residually \(p\).

Lifting a basis of \(G/[G,G]\cong\Z^r\) gives a homomorphism
\(\iota\colon F_r\to G\). For every \(j\) the induced map
\[
  F_r/\gamma_jF_r\longrightarrow G/\gamma_jG
\]
is surjective, since a generating set modulo the commutator subgroup
generates a nilpotent group. It is an isomorphism, since the two groups
are isomorphic and finitely generated nilpotent groups are Hopfian.
Since every finite \(p\)-group is nilpotent, precomposition with
\(\iota\) gives a bijection
\(\operatorname{Hom}(G,P)\to\operatorname{Hom}(F_r,P)\) for every
finite \(p\)-group \(P\). This identifies the two pro-\(p\) completions.
\end{proof}

A nonabelian free pro-\(p\) group contains \(\Fp 2\) as the closed
subgroup generated by two members of a free basis. For every \(a\geq 0\),
the kernel of an epimorphism from \(\Fp 2\) onto the cyclic group of
order \(p^a\) is free pro-\(p\) of rank \(1+p^a\) by the Schreier
formula \cite[Section~3.6]{RZ}. Taking a subset of a free basis gives
a copy of \(\Fp r\) for any prescribed finite \(r\), once \(a\) is large
enough. This proves the implication from Conjecture~\ref{conj:para}
to Conjecture~\ref{conj:abstract}.

\step{Generic matrices}
Fix \(d\geq 2\) and \(n\geq 1\). Let
\[
  \mathbf t=\bigl\{t_{ij}^{(\ell)}\mid
    1\leq i,j\leq n,\ 1\leq\ell\leq d\bigr\}
\]
be a set of \(dn^2\) independent commuting indeterminates. For each
\(\ell\), let \(X_\ell\) be the \(n\times n\) matrix whose
\((i,j)\)-entry is \(t_{ij}^{(\ell)}\). Put \(A=\Z_p\series{\mathbf t}\),
with maximal ideal \(\mathfrak m=(p,\mathbf t)\).
The multiplicative group \(I+M_n(\mathfrak m)\) is a pro-\(p\) group,
since the successive quotients of its filtration by the subgroups
\(I+M_n(\mathfrak m^k)\), \(k\geq 1\), are finite elementary abelian
\(p\)-groups.
Thus there is a continuous homomorphism
\[
   \pi\colon\Fp d\longrightarrow\GL_n(A),\qquad
   u_\ell\longmapsto I+X_\ell\quad(1\leq\ell\leq d),
\]
where \(u_1,\ldots,u_d\) is a free pro-\(p\) basis.
We give a version of Zubkov's generic matrix argument \cite{Z}
(see also \cite[Section~2.1]{BZ}) that applies to arbitrary pro-\(p\)
images in \(\GL_n(R)\).

\Needspace{7\baselineskip}
\begin{proposition}\label{prop:generic}
For \(w\in\Fp d\) the following conditions are equivalent.
\begin{enumerate}[label=\textup{(\roman*)},leftmargin=2.4em,itemsep=1pt,topsep=4pt]
\item\label{it:all}
Every continuous homomorphism \(\Fp d\to\GL_n(R)\), for every
pro-\(p\) ring \(R\), kills \(w\).
\item\label{it:zp}
Every continuous homomorphism \(\Fp d\to\GL_n(\Z_p)\) kills \(w\).
\item\label{it:gen}
\(\pi(w)=I\).
\end{enumerate}
\end{proposition}

\begin{proof}
Condition~\ref{it:all} implies~\ref{it:zp}. Suppose~\ref{it:zp} holds.
Specializing the variables in \(\mathbf t\) to elements of \(p\Z_p\)
turns \(\pi\) into a continuous homomorphism \(\Fp d\to\GL_n(\Z_p)\).
By~\ref{it:zp} it kills \(w\), so every entry of \(\pi(w)-I\) vanishes
under every such specialization.

These specializations separate the elements of \(A\). Indeed, if
\(f\ne 0\) has lowest nonzero homogeneous part \(f_m\)
of degree \(m\), choose \(\mathbf b\in\Z_p^{dn^2}\) with
\(f_m(\mathbf b)\ne 0\). Then
\[
   p^{-km} f(p^k\mathbf b)\ \longrightarrow\ f_m(\mathbf b)
   \qquad (k\to\infty).
\]
Hence \(f(p^k\mathbf b)\ne0\) for large \(k\), proving the separation
claim and thus~\ref{it:gen}.

Assume~\ref{it:gen}. To prove~\ref{it:all} it suffices to work over a
nonzero finite ring \(S\) of \(p\)-power order, since the finite projections of
\(R\) separate points. Let \(\rho\colon\Fp d\to\GL_n(S)\) be continuous
and write \(g_i=\rho(u_i)\) and \(D_i=g_i-I\). The finite \(p\)-group
\(P=\rho(\Fp d)\) acts on the additive \(p\)-group \(V=S^n\).
There is a \(P\)-invariant series
\[
   0=V_0<V_1<\cdots<V_h=V
\]
with trivial action on each successive quotient. In fact, orbit counting
gives a nonzero fixed point in every nonzero quotient by a \(P\)-invariant
subgroup, so we can take one factor of order \(p\) at a time.
Thus \(D_i V_j\subseteq V_{j-1}\) for all \(i,j\) with \(j\geq 1\), and
every product of \(h\) of the \(D_i\) is zero.

The entries of the \(D_i\) need not be nilpotent, so we cannot simply
substitute \(D_i\) for \(X_i\) in a power series. Instead, introduce an
indeterminate \(t\) and define
\[
  \sigma\colon A\longrightarrow S[t]/(t^h),\qquad
  t_{ij}^{(\ell)}\longmapsto t(D_\ell)_{ij}.
\]
This is a continuous ring homomorphism since \(p\) and \(t\) are
nilpotent in the target. Applying \(\sigma\) entrywise to \(\pi\)
gives a homomorphism \(\rho_t\) sending \(u_i\) to \(I+tD_i\).
It kills \(w\). Indeed, by~\ref{it:gen} we have
\(\rho_t(w)=\sigma(\pi(w))=\sigma(I)=I\).

To deduce that \(\rho\) kills \(w\), we would like to set \(t=1\).
This is impossible in \(S[t]/(t^h)\). We therefore replace \(w\)
by a finite word. By density, the subgroup generated by the \(u_i\)
maps onto the finite image of \((\rho,\rho_t)\). Since inverses there
are positive powers, we can choose a positive word \(v\) in the \(u_i\)
with
\[
  \rho(v)=\rho(w),\qquad \rho_t(v)=\rho_t(w)=I.
\]
Now form the matrix polynomial
\[
  F(t)=v(I+tD_1,\ldots,I+tD_d)-I\in M_n(S[t]).
\]
The coefficient of \(t^j\) for \(j\geq 1\) is a sum of products of
\(j\) of the \(D_i\), so it vanishes for \(j\geq h\). But \(F(t)\)
reduces to \(\rho_t(v)-I=0\) modulo \(t^h\), so all the lower
coefficients vanish as well. Evaluating at \(t=1\) now gives
\(\rho(w)=\rho(v)=I\).
\end{proof}

\begin{proof}[Proof of Corollary~\ref{cor:main} from Theorem~\ref{thm:main}]
By Lemma~\ref{lem:completion}, the group of Theorem~\ref{thm:main}
embeds in \(\Fp 2\) for every \(p\). This proves the first assertion.
Since \(A\) embeds in \(\C\) as an abstract ring, the generic map
\(\pi\) for \(n=2\) cannot be injective. Any nonidentity element of
its kernel gives the required identity by Proposition~\ref{prop:generic}.
The same argument for arbitrary \(n\) proves that
Conjecture~\ref{conj:power} implies Conjecture~\ref{conj:law}, using
only \(k=dn^2\). The converse follows by applying the identity to a
putative embedding.
\end{proof}

\section{Proof of Theorem~\ref{thm:main}}\label{sec:proof}

We begin with a sketch of the proof. We shall construct a parafree
group \(G\) of rank two and label the vertices of a binary tree of depth
four by elements of \(G\). An explicit three-dimensional representation
will distinguish the sixteen leaf labels. Suppose now that \(G\)
admits a faithful two-dimensional complex representation. We shall
show that on each edge one of three fixed matrices conjugates the image
of the parent label to that of the child label. These matrices
commute, so the image of a leaf depends only on how often each
matrix is used along the path from the root. The three counts sum
to four, giving just \(\binom{6}{2}=15\) possible triples. Two of
the sixteen distinct leaf labels must therefore have the same
image, contradicting faithfulness.

\step{Construction}
As in Corollary~\ref{cor:recursive}, for a fixed group element \(y\)
write \(\phi(z)=yzy^{-1}\) and put
\[
 f(z)=z\,\phi(z)^{-1}\phi^3(z),\qquad
 g(z)=z\,\phi^2(z)^{-1}\phi^3(z).
\]
The vertices of our tree are the strings \(v\) of length at most four
in the alphabet \(\{1,-1\}\). The root is the empty string. For
\(|v|<4\) and \(\eps\in\{1,-1\}\) we draw an edge of sign \(\eps\)
from \(v\) to \(v\eps\). Label each vertex \(v\) by \(x_v\) and
each edge \(v\to v\eps\) by \(z_{v\eps}\).
Let \(H\) be the group generated by \(y\) and all these labels,
with two relations for each edge,
\begin{equation}\label{edge}
 f(z_{v\eps})=x_v^\eps,\qquad g(z_{v\eps})=x_{v\eps}^\eps.
\end{equation}
Write \(x=x_{\varnothing}\) for the label of the root and set
\(G=H/\bigcap_{n\ge1}\gamma_n H\).

We claim that for any \(y\) in a nilpotent group the map \(f\) is bijective.
Indeed, \(f\) is the identity in an abelian group. Inducting on the
nilpotency class, we can solve \(f(z)=w\) uniquely modulo the center.
If \(z_0\) lifts this solution then \(c=f(z_0)^{-1}w\) is central.
Since \(f(z_0c')=f(z_0)c'\) for every central \(c'\), the unique solution
is \(z_0c\).

Consequently, arbitrary images of \(x,y\) in a nilpotent group extend
uniquely to a homomorphism from \(H\). At each edge the first equation
in \eqref{edge} determines the image of \(z_{v\eps}\), and the second
then determines the image of \(x_{v\eps}\). It follows that
\(H/\gamma_n H\) has the universal property of the free
nilpotent group of class at most \(n-1\) on \(x,y\). Passing to \(G\) preserves
these quotients and makes the group residually nilpotent. In particular,
\[
 G/\gamma_n G\cong H/\gamma_n H\cong F_2/\gamma_n F_2\qquad(n\ge1),
\]
so \(G\) is parafree of rank two. It is finitely generated because the
tree is finite.

We shall also use the fact that \(x,y\) form a free basis of the
abstract subgroup they generate in \(G\). Indeed, the homomorphism \(F_2\to G\) sending
the free generators to \(x,y\) induces the isomorphisms on nilpotent
quotients just proved. Its kernel is therefore contained in
\(\bigcap_{n\geq1}\gamma_n F_2\), which is trivial since free groups
are residually nilpotent.

\step{Sixteen distinct leaves}
Let \(R=\Z_{(2)}\) be the ring of rationals with odd denominator. The invertible upper
triangular \(3\times3\) matrices over \(R\) form a residually nilpotent group,
since their reductions modulo \(2^m\) are finite \(2\)-groups and separate points.
Indeed, the diagonal entries reduce to units modulo \(2^m\), of which there
are \(2^{m-1}\), and each entry above the diagonal has \(2^m\) possibilities.
Thus homomorphisms from \(H\) to this group factor through \(G\). Set
\[
 U(a,b,c)=\begin{pmatrix}1&a&c\\0&1&b\\0&0&1\end{pmatrix},
 \qquad y\longmapsto D=\diag(3,-1,1),\qquad x\longmapsto U(1,1,0).
\]
Conjugation by \(D\) takes \((a,b,c)\) to \((-3a,-b,3c)\). Using
\[
 U(a,b,c)U(a',b',c')=U(a+a',b+b',c+c'+ab'),
\]
we get, for \(Z=U(a,b,c)\),
\begin{equation}\label{tri}
 f(Z)=U(-23a,b,25c),\qquad g(Z)=U(-35a,-b,19c+16ab).
\end{equation}
Since \(23\) and \(25\) are units in \(R\), we can solve \eqref{edge} recursively
with all vertex and edge matrices of the form \(U(a,b,c)\) with \(ab\ne0\).

Since \(U(a,b,c)^{-1}=U(-a,-b,ab-c)\), the coordinate
\(r(U(a,b,c))=1-2c/(ab)\) changes sign under inversion. By \eqref{tri},
\[
 r(f(Z))=1+\frac{50c}{23ab},\qquad
 r(g(Z))=\frac{3}{35}-\frac{38c}{35ab}.
\]
Eliminating \(c/(ab)\) gives \(875r(g(Z))+437r(f(Z))=512\).
Thus at each edge
\begin{equation}\label{eq:r-edge}
 r(x_{v\eps})=-\frac{437}{875}\,r(x_v)+\frac{512}{875}\,\eps,
\end{equation}
where we identify the labels with their images. Put \(\lambda=-437/875\).
For a leaf \(v=\eps_1\eps_2\eps_3\eps_4\) we obtain
\[
 r(x_v)=\lambda^4r(x)+\frac{512}{875}
             \sum_{j=1}^4\lambda^{4-j}\eps_j .
\]
If two paths differ last at position \(j\), the corresponding terms in
the two sums differ by \(2|\lambda|^{4-j}\) in absolute value. The
total contribution of the earlier differences is at most
\[
 2|\lambda|^{4-j}\sum_{i=1}^{\infty}|\lambda|^i
   <2|\lambda|^{4-j},
\]
since \(|\lambda|<1/2\). Thus the sixteen leaf labels are distinct in \(G\).

\step{An invariant of the root}
Suppose that \(\rho\colon G\to\GL_2(\C)\) is faithful. Write
\(X_v=\rho(x_v)\) for the image of each vertex label, and put
\(X=X_{\varnothing}=\rho(x)\) and \(Y=\rho(y)\).

We first show that \(X\) and \(Y\) have no common invariant line.
Indeed, faithfulness identifies \(\langle X,Y\rangle\) with the
free group \(\langle x,y\rangle\) of rank two.
If \(X\) and \(Y\) preserved a common line, we could make them both
upper triangular by choosing a basis starting with a vector on that
line. Every commutator would then have both diagonal entries equal
to one. The derived subgroup of \(\langle X,Y\rangle\) would therefore
lie in the abelian group of upper unitriangular \(2\times2\) matrices,
which is impossible for a nonabelian free group.

One can see the contradiction explicitly in the triangular
representation above. Put \(c=yxy^{-1}x^{-1}\). The images of \(c\)
and \(ycy^{-1}\) have first superdiagonals \((-4,-2)\) and \((12,2)\),
respectively. By the multiplication rule for \(U\), their products in
opposite orders differ in the upper right entry by
\((-4)\cdot2-12\cdot(-2)=16\). Thus these two elements of the derived
subgroup of \(\langle x,y\rangle\) do not commute in \(G\).
Faithfulness gives the same conclusion for their images under \(\rho\).

For the matrix calculations we multiply \(Y\) by a scalar so that
\(\det Y=1\). This changes neither its invariant lines nor its action
by conjugation. For \(C\in\GL_2(\C)\) put
\[
 Q(C)=\det(Y-CYC^{-1}).
\]
We claim that \(Q(X)\ne0\). Indeed, put
\(W=YX-XY=(Y-XYX^{-1})X\). We have \(W\ne0\), since otherwise
\(\rho(c)=I\). If \(Q(X)=0\), then \(W\) is singular, so its kernel
is a line. By Cayley--Hamilton,
\[
 XW+WX=YX^2-X^2Y=(\tr X)W,\qquad
 YW+WY=Y^2X-XY^2=(\tr Y)W.
\]
Choose \(0\ne v\in\ker W\). Applying these identities to \(v\) gives
\(WXv=WYv=0\). Thus \(Xv\) and \(Yv\) both belong to
\(\ker W=\C v\), making this line invariant under both \(X\) and \(Y\).
We have just ruled this out. Hence \(W\) is invertible and
\(Q(X)=\det W/\det X\ne0\).

\Needspace{9\baselineskip}
\step{The calculation for one edge}
Fix an edge \(v\to v\eps\), and let \(Z=\rho(z_{v\eps})\). Put
\[
 T=ZYZ^{-1},\quad s=\tr Y,\quad \delta=\tr(YT),\quad
 M=s(\delta-1)I-Y.
\]
Writing out the definitions of \(f\) and \(g\), we get
\[
 A=f(Z)=TY^2ZY^{-3},\qquad B=g(Z)=T^2YZY^{-3}.
\]
By \eqref{edge}, \(A=X_v^\eps\) and \(B=X_{v\eps}^\eps\).
Thus for \(\eps=1\), \(A\) and \(B\) are the images of the labels
at the origin and endpoint of the edge, respectively. For \(\eps=-1\)
they are the inverses of those images.

We claim that \(MA=BM\). Once we know that \(M\) is invertible,
this will give the desired conjugation along the edge.

Since \(Y\) and \(T\) both have trace \(s\) and determinant one,
Cayley--Hamilton gives \(TY^2-T^2Y=Y-T\). Hence
\[
 A-B=(Y-T)ZY^{-3}.
\]
Applying Cayley--Hamilton to \(YT\) and \(TY\), both of trace
\(\delta\) and determinant one, gives
\[
 YTY-TYT=(\delta Y-T^{-1})-(\delta T-Y^{-1})=(\delta-1)(Y-T).
\]
Using \(TZ=ZY\) and \(Y^2=sY-I\), we now compute
\begin{align*}
 YA-AY
   &=(YTY^2-TY^2T)ZY^{-3}\\
   &=\bigl(s(YTY-TYT)-(Y-T)T\bigr)ZY^{-3}\\
   &=(Y-T)\bigl(s(\delta-1)I-T\bigr)ZY^{-3}\\
   &=(Y-T)ZY^{-3}\bigl(s(\delta-1)I-Y\bigr)=(A-B)M.
\end{align*}
Since \(M=s(\delta-1)I-Y\), the left side is \(AM-MA\).
Cancelling \(AM\) gives \(MA=BM\), or equivalently
\begin{equation}\label{eq:intertwine}
  M f(Z)=g(Z)M.
\end{equation}
To see when \(M\) is invertible, take determinants in
\(YA-AY=(A-B)M\). Since \(YA-AY=(Y-AYA^{-1})A\) and
\(A-B=(Y-T)ZY^{-3}\), we get
\[
 Q(A)\det A=\det(Y-T)\det Z\det M.
\]
Now \(\det A=\det Z\) and \(T=ZYZ^{-1}\), so
\begin{equation}\label{cubic}
 Q(A)=Q(Z)\det M=(2-s^2+\delta)\det\bigl(s(\delta-1)I-Y\bigr).
\end{equation}
Here we used \(\det(Y-T)=2-\tr(YT^{-1})\) and \(T^{-1}=sI-T\).

\step{At most fifteen images}
We shall prove by induction down the tree that
\(Q(X_v)=Q(X)\) at every vertex \(v\). We use two invariance
properties of \(Q\). First, \(Q(C^{-1})=Q(C)\), since
\[
 Y-C^{-1}YC=-C^{-1}(Y-CYC^{-1})C
\]
and negating a \(2\times2\) matrix leaves its determinant unchanged.
Second, if \(S\) is invertible and commutes with \(Y\), then
\(Q(SCS^{-1})=Q(C)\). Indeed, conjugating \(Y-CYC^{-1}\) by \(S\)
gives \(Y-(SCS^{-1})Y(SCS^{-1})^{-1}\).

At the root we have \(X_{\varnothing}=X\). Suppose that
\(Q(X_v)=Q(X)\) and consider the edge from \(v\) to \(v\eps\).
By invariance under inversion,
\[
  Q(A)=Q(X_v^\eps)=Q(X_v)=Q(X)\ne0.
\]
By \eqref{cubic}, both \(Q(Z)\) and \(\det M\) are nonzero.
We can therefore use \eqref{eq:intertwine} to write \(B=MAM^{-1}\).
Taking inverses when \(\eps=-1\), we obtain in either case
\[
  X_{v\eps}=B^\eps=M A^\eps M^{-1}=M X_v M^{-1}.
\]
Since \(M=s(\delta-1)I-Y\) commutes with \(Y\), the second invariance
property gives \(Q(X_{v\eps})=Q(X_v)=Q(X)\). This completes the
induction.

It remains to count the matrices \(M\) that can occur as the edge
varies. At each edge we now know that \(Q(A)=Q(X)\). Substituting
\(\det(aI-Y)=a^2-sa+1\) with \(a=s(\delta-1)\) into \eqref{cubic}
gives \(P_s(\delta)=Q(X)\), where
\begin{equation}\label{eq:poly}
  P_s(u)=(2-s^2+u)\bigl(s^2(u-1)^2-s^2(u-1)+1\bigr).
\end{equation}
Both \(s=\tr Y\) and \(Q(X)\) are fixed throughout the tree. Thus
every \(\delta\) is a root of the same polynomial \(P_s(u)-Q(X)\).
This polynomial has degree at most three and is nonzero, since its
value at \(u=s^2-2\) is \(-Q(X)\ne0\). There are at most three
possible values of \(\delta\), and each determines \(M\) uniquely by
the formula \(M=s(\delta-1)I-Y\).

Denote the resulting matrices by \(M_1,M_2,M_3\), repeating one if
necessary. They commute because they are polynomials in \(Y\).
Along a path from the root to a leaf we conjugate \(X\) four times.
The order of the four conjugations is immaterial, so the image of
the leaf label has the form
\[
  LXL^{-1}, \qquad L=M_1^{a_1}M_2^{a_2}M_3^{a_3},
  \qquad a_i\geq 0,\quad a_1+a_2+a_3=4.
\]
There are only \(\binom{4+3-1}{3-1}=15\) such triples of nonnegative
integers. Two of the sixteen distinct leaf labels must have the same image,
contrary to faithfulness. This proves Theorem~\ref{thm:main}.\hfill\(\square\)

\section{A recursive identity}\label{sec:recursion}

Here is a summary of the proof of Corollary~\ref{cor:recursive}.
In Section~\ref{sec:proof} we used all sixteen leaves because
\(P_s(\delta)=Q(X)\) allowed up to three choices for \(\delta\).
We will show that in the generic representation of
Section~\ref{sec:prelim} the labels of the two children of the root
already have the same image. Indeed, on both edges out of the root
\(\delta\) has constant term \(2\). This condition singles out one
solution of the equation, so the same conjugating matrix \(M\) works
on both edges. The recursion in \eqref{eq:recursion} arises by
approximating the two vertex labels by finite words in \(x,y\).

\begin{proof}[Proof of Corollary~\ref{cor:recursive}]
Write \(x_+,x_-\) for the labels of the two children of the root
and \(z_+,z_-\) for the labels of the edges leading to them.
In \(G\) the relations \eqref{edge} at the root read
\[
  f(z_+)=x,\qquad f(z_-)=x^{-1},\qquad
  g(z_+)=x_+,\qquad g(z_-)=x_-^{-1}.
\]
The element we want the generic representation to kill is
\[
  x_+x_-^{-1}=g(z_+)\,g(z_-).
\]
This element is nontrivial in \(G\). Indeed, in the triangular representation of
Section~\ref{sec:proof}, formula~\eqref{eq:r-edge} gives
\[
  r(x_\pm)=-\frac{437}{875}r(x)\pm\frac{512}{875},
  \qquad r(x_+)-r(x_-)=\frac{1024}{875}\ne0.
\]

\step{The finite words}
To approximate the vertex labels \(x_\eps\) by words in \(x,y\),
we first approximate the edge generators \(z_\eps\). In each
nilpotent quotient of \(G\), the first relation in \eqref{edge}
determines \(z_\eps\) as the unique solution of \(f(z)=x^\eps\).
The second then gives \(x_\eps=g(z_\eps)^\eps\).

The proof of bijectivity of \(f\) in nilpotent groups suggests how
to improve an approximate solution \(z\). Recall that \(f(zc)=f(z)c\)
whenever \(c\) is central. Thus, if the error \(f(z)^{-1}x^\eps\)
is central, multiplying \(z\) on the right by this error solves the
equation. Starting with \(1\) and repeating this correction gives
exactly the finite words \(z_{\eps,k}\) of \eqref{eq:recursion}.

More precisely, put \(e_k=f(z_{\eps,k})^{-1}x^\eps\) for a fixed sign
\(\eps\). We claim that \(e_k\in\gamma_{k+1}F_2\). This holds for
\(k=0\). If it holds for \(k\), then \(e_k\) is central modulo
\(\gamma_{k+2}F_2\), so
\[
  f(z_{\eps,k+1})=f(z_{\eps,k}e_k)
  \equiv f(z_{\eps,k})e_k=x^\eps\pmod{\gamma_{k+2}F_2}.
\]
This proves the claim by induction.

\Needspace{7\baselineskip}
\step{The pro-\(p\) word}
Fix a prime \(p\). By Lemma~\ref{lem:completion} and the construction
in Section~\ref{sec:proof}, \(G\) embeds in its pro-\(p\) completion
\(\Fp 2\) with free pro-\(p\) basis \(x,y\). In every finite quotient
of \(\Fp 2\) of nilpotency class \(c\), the image of \(z_{\eps,k}\)
solves \(f(z)=x^\eps\) for \(k\geq c\). By the uniqueness proved in
Section~\ref{sec:proof}, this image coincides with that of \(z_\eps\).
Consequently in \(\Fp 2\) we have
\[
  z_{\eps,k}\longrightarrow z_\eps,\qquad
  w_k\longrightarrow w_p=g(z_+)\,g(z_-)=x_+x_-^{-1}\ne1.
\]

\Needspace{10\baselineskip}
\step{The identity}
By Proposition~\ref{prop:generic} it remains to prove \(\pi(w_p)=I\)
for the generic representation with \(d=n=2\), \(u_1=x\) and \(u_2=y\).
View the entries of the generic matrices in
\(\mathcal R=\Q_p\series{\mathbf t}\) and put
\[
  X=\pi(x),\qquad
  Y=\frac{\pi(y)}{\sqrt{\det\pi(y)}},\qquad
  Z_\pm=\pi(z_\pm).
\]
We take the formal square root with constant term \(1\). It exists
even for \(p=2\), since \(2\) is invertible in \(\Q_p\).
Specializing \(\mathbf t=0\) in the original representation gives
the trivial homomorphism, so \(X,Y,Z_\pm\) have constant term \(I\).
Scaling \(\pi(y)\) leaves conjugation unchanged, so \(f(Z_\pm)=X^{\pm1}\).

We apply the calculation for one edge in Section~\ref{sec:proof} to
\(Z_+\) and \(Z_-\). Put
\[
  s=\tr Y,\qquad \delta_\pm=\tr(YZ_\pm YZ_\pm^{-1}),\qquad
  M_\pm=s(\delta_\pm-1)I-Y.
\]
The identities \eqref{eq:intertwine} and \eqref{cubic} follow from
Cayley--Hamilton over \(\mathcal R\) just as over \(\C\). With \(P_s\)
as in \eqref{eq:poly} and \(Q(C)=\det(Y-CYC^{-1})\), we obtain
the two intertwining identities
\begin{equation}\label{eq:root-intertwining}
  M_+X=g(Z_+)M_+,\qquad M_-X^{-1}=g(Z_-)M_-
\end{equation}
and the equations \(P_s(\delta_\pm)=Q(X^{\pm1})\).
The same calculation as in Section~\ref{sec:proof} gives
\(Q(X^{-1})=Q(X)\), so \(P_s(\delta_+)=P_s(\delta_-)\).

Both \(\delta_\pm\) and \(s\) have constant term \(2\). By
\eqref{eq:poly}, \(P_2(u)=(u-2)(2u-3)^2\), so \(P_2'(2)=1\).
In the polynomial factorization
\[
  P_s(u)-P_s(v)=(u-v)D_s(u,v)
\]
the factor \(D_s(\delta_+,\delta_-)\) has constant term
\(D_2(2,2)=P_2'(2)=1\). It is a unit in \(\mathcal R\), so
\(\delta_+=\delta_-\). Hence \(M_+=M_-=M\), say. Its constant term
is \(I\), so \(M\) is invertible. By \eqref{eq:root-intertwining},
\[
  g(Z_+)=MXM^{-1},\qquad g(Z_-)=MX^{-1}M^{-1}.
\]
These matrices are inverses of one another. Thus
\(\pi(x_+)=g(Z_+)=g(Z_-)^{-1}=\pi(x_-)\), proving \(\pi(w_p)=I\).

\step{A single profinite word}
In any finite quotient \(D\) of \(F_2\), the recursion \eqref{eq:recursion}
produces the pairs \((z_{1,k},z_{-1,k})\) by iterating a fixed map
of the finite set \(D^2\). Hence the images of
\(w_k\) are eventually periodic. For all sufficiently large \(m\),
the index \(m!\) lies beyond the initial segment and is divisible by
the period. Thus \(w_{m!}\) is eventually constant in every finite
quotient, and \(w=\lim_m w_{m!}\) exists in \(\widehat F_2\).
For each prime \(p\) the full sequence converges to \(w_p\) in
\(\Fp 2\), so the natural projection sends \(w\) to \(w_p\).
Thus \(w\) and \(w_p\) have the same value on every pair of elements
of a pro-\(p\) group. By the argument following Corollary~\ref{cor:main},
neither \(w_p\) nor \(w\) is a finite word.
\end{proof}

For \(d>2\) we may use the same words in the first two generators.
The retraction onto those two generators shows that \(w_p\) remains
nontrivial.

\step{Why we pass to a subsequence}
The full sequence \((w_k)\) does not converge in \(\widehat F_2\).
Indeed, take \(x=(2\,4)(3\,5)\) and \(y=(1\,2\,3\,4\,5)\) in \(S_5\),
composing from right to left. Since \(x=x^{-1}\), the two sequences
\((z_{\eps,k})\) coincide. Direct substitution gives
\[
  x f(x)^{-1}x=y,\qquad y f(y)^{-1}x=x.
\]
Thus, starting at \(k=1\), the common sequence alternates between
\(x\) and \(y\), and \(w_k\) alternates between
\(g(x)^2=(1\,3\,4\,5\,2)\) and \(g(y)^2=y^2=(1\,3\,5\,2\,4)\).

\Needspace{10\baselineskip}
\section{Representations over arbitrary commutative rings}\label{sec:rings}

We now strengthen Theorem~\ref{thm:main} and Corollary~\ref{cor:main}
in two ways. We allow any commutative ring with identity as the
coefficient ring, and we obtain a common kernel element for all
abstract homomorphisms. No topology on the ring is needed.

\begin{theorem}\label{thm:rings}
Let \(G\) be the parafree group of rank two constructed in
Section~\ref{sec:proof}. For every commutative ring \(R\) with identity,
every homomorphism \(G\to\GL_2(R)\) has nontrivial kernel.
\end{theorem}

\begin{proof}
We first check that the argument of Section~\ref{sec:proof} works
over fields of arbitrary characteristic. We then use an argument of
Mathieu \cite[Lemmas~11 and~12]{Ma} to pass from fields to rings
without changing the degree of the representation.

\step{Fields}
Suppose that \(\rho\colon G\to\GL_2(K)\) is faithful, where \(K\)
is a field. We may replace \(K\) by its algebraic closure. Recall that
the triangular representation over \(\Z_{(2)}\) was used to distinguish
the sixteen leaf labels in \(G\). Once we know that they are distinct
in \(G\), their images under \(\rho\) must be distinct as well.
This distinction matters in characteristic two. If we reduced the
triangular matrices themselves modulo \(2\), then \(D\) would become
the identity. Conjugation by \(D\) would be trivial, so that
\(f(Z)=g(Z)=Z\) and \eqref{edge} would give the same matrix at every
vertex.

Put \(X=\rho(x)\) and \(Y_0=\rho(y)\). By faithfulness,
\(\langle X,Y_0\rangle\cong\langle x,y\rangle\) is free of rank two. They cannot preserve a
common line, since in a basis adapted to such a line the commutator
subgroup would be upper unitriangular and hence abelian. Choose
\(b\in K\) with \(b^2=\det Y_0\) and put \(Y=b^{-1}Y_0\). This gives
\(\det Y=1\) even in characteristic two. The scalar change preserves
both the invariant lines and the conjugation action of \(Y_0\).

As before, put \(Q(C)=\det(Y-CYC^{-1})\). The matrix \(W=YX-XY\)
is nonzero, since \(X\) and \(Y_0\) do not commute. If \(W\) were
singular, the identities
\[
 XW+WX=(\tr X)W,\qquad YW+WY=(\tr Y)W
\]
would give \(WXv=WYv=0\) for every \(v\in\ker W\). Thus the line
\(\ker W\) would be invariant under both \(X\) and \(Y_0\).
It follows that \(Q(X)=\det W/\det X\ne0\).

For an edge \(v\to v\eps\), write \(X_v=\rho(x_v)\),
\(Z=\rho(z_{v\eps})\), \(A=X_v^\eps\) and \(B=X_{v\eps}^\eps\).
With \(s=\tr Y\), \(\delta=\tr(YZYZ^{-1})\) and
\(M=s(\delta-1)I-Y\), equations \eqref{eq:intertwine},
\eqref{cubic} and \eqref{eq:poly} give
\[
 MA=BM,\qquad Q(A)=Q(Z)\det M=P_s(\delta).
\]
Indeed, the calculations use only Cayley--Hamilton and the group
relations \eqref{edge}, and involve no division by \(2\).
Starting at the root, suppose \(Q(X_v)=Q(X)\). Invariance under
inversion gives \(Q(A)=Q(X)\ne0\), so \(M\) is invertible.
The intertwining identity then gives
\(X_{v\eps}=MX_vM^{-1}\) for either sign. Since \(M\) commutes with
\(Y\), we obtain \(Q(X_{v\eps})=Q(X_v)\), completing the induction.

Consequently every edge gives a root of \(P_s(u)-Q(X)\). Its value
at \(u=s^2-2\) is \(-Q(X)\ne0\) in \(K\), so even if the degree drops,
this is a nonzero polynomial of degree at most three. There are at
most three choices for \(\delta\), hence at most three choices for
\(M\). These matrices commute. Thus the image of a leaf label
depends only on how many times each matrix occurs along the four
edges leading to that leaf. There are at most
\(\binom{6}{2}=15\) such images, contradicting the distinctness of
the sixteen leaf images.

\step{Commuting normal subgroups}
If two ideals of \(R\) have zero product, the kernels of the two
reduction maps on \(\GL_2(R)\) commute elementwise, as we shall
see below. To apply Mathieu's argument we
therefore need to show that if two normal subgroups of \(G\)
commute elementwise, one of them is trivial.
We use Baumslag's theorem that every two-generator subgroup of a
parafree group is free \cite[Theorem~4]{B}.

First, the centralizer \(C_G(a)\) of any \(a\ne1\) is abelian.
Indeed, let \(b,c\) be nonidentity elements of \(C_G(a)\).
By Baumslag's theorem the groups \(\langle a,b\rangle\) and
\(\langle a,c\rangle\) are free. Since both are abelian and nontrivial,
each is infinite cyclic. There are
therefore nonzero integers \(i,j,k,\ell\) such that
\(b^i=a^j\) and \(c^k=a^\ell\). It follows that
\[
 b^{i\ell}=a^{j\ell}=c^{kj}\ne1.
\]
This common power commutes with both \(b\) and \(c\). The free group
\(\langle b,c\rangle\) thus has nontrivial center, so it is cyclic.
In particular \(b\) and \(c\) commute. Since \(G\) is nonabelian,
its center must be trivial. Indeed, the centralizer of a nonidentity
central element would be all of \(G\).

Next, suppose that \(N\) is an abelian normal subgroup of \(G\)
and take \(1\ne a\in N\). Choose \(g\in G\) which does not commute
with \(a\). Then \(\langle a,g\rangle\) is free of rank two, with
free basis \(a,g\). Indeed, the surjection from \(F_2\) defined by
this generating pair is an isomorphism since \(F_2\) is Hopfian.
But \(gag^{-1}\in N\), so \(a\) and \(gag^{-1}\) commute. This is
impossible, since
\[
 a(gag^{-1})a^{-1}(ga^{-1}g^{-1})
\]
is a nonempty reduced word in that basis. Thus \(G\) has no
nontrivial abelian normal subgroup. If two nontrivial normal subgroups
commuted elementwise, one would lie in the abelian centralizer of a
nonidentity element of the other, a contradiction.

\step{Reduction to a field}
Suppose now that \(\rho\colon G\to\GL_2(R)\) is faithful. Among all
ideals \(J\) of \(R\) for which the composite
\[
 G\xrightarrow{\rho}\GL_2(R)\longrightarrow\GL_2(R/J)
\]
is faithful, choose one maximal under inclusion. To justify the choice,
the zero ideal has the required property, and the union of any
nonempty chain of such ideals again has it. Indeed, if all four entries
of \(\rho(g)-I\) belong to the union, a single ideal in the chain
contains them all, forcing \(g=1\). Zorn's lemma now applies.

Write \(S=R/J\) and denote the resulting embedding by
\(\bar\rho\colon G\hookrightarrow\GL_2(S)\). Since \(G\ne1\),
the ring \(S\) is nonzero. Every nonzero ideal of \(S\) lifts to an ideal of \(R\) strictly
containing \(J\). By the choice of \(J\), reduction modulo any such
ideal of \(S\) destroys faithfulness. Suppose \(u,v\in S\)
are nonzero and \(uv=0\). The kernels of the reductions of
\(\bar\rho\) modulo \((u)\) and \((v)\) are then nontrivial normal
subgroups of \(G\). For elements of the first and second kernels,
respectively, the images under \(\bar\rho\) have the form \(I+uA\)
and \(I+vB\), where \(A,B\in M_2(S)\). But
\[
 (I+uA)(I+vB)=I+uA+vB=(I+vB)(I+uA).
\]
Since \(\bar\rho\) is faithful, the two kernels commute elementwise.
We have just proved that this is impossible. Hence \(S\) is an
integral domain. Embedding \(S\) in its fraction field gives a
faithful representation of \(G\) of degree two over a field,
contradicting the first part of the proof.
\end{proof}

\Needspace{16\baselineskip}
\begin{corollary}\label{cor:rings}
For every prime \(p\) and every \(d\geq2\) there exists
\(1\ne \omega_p\in\Fp d\) with the following property. For every
commutative ring \(R\) with identity and every abstract homomorphism
\(\rho\colon\Fp d\to\GL_2(R)\), we have \(\rho(\omega_p)=I\).
In particular, no nonabelian free pro-\(p\) group of any rank
embeds as an abstract group in \(\GL_2(R)\) for any such \(R\).
\end{corollary}

\begin{proof}
By Theorem~\ref{thm:rings}, each homomorphism \(G\to\GL_2(R)\)
has a nonidentity element in its kernel. We claim that one element
of \(G\) works for all these homomorphisms, even as \(R\) varies. Suppose that for every \(1\ne g\in G\) we could
choose a commutative ring \(R_g\) with identity and a homomorphism
\(\rho_g\colon G\to\GL_2(R_g)\) with \(\rho_g(g)\ne I\). Then
\[
 G\longrightarrow\prod_{1\ne g\in G}\GL_2(R_g)
   \cong\GL_2\Bigl(\prod_{1\ne g\in G}R_g\Bigr),\qquad
 h\longmapsto\bigl(\rho_g(h)\bigr)_{g\ne1}
\]
would be injective, since the coordinate indexed by \(h\) detects
\(h\) whenever \(h\ne1\). The displayed isomorphism holds because
a matrix over a product of rings is invertible precisely when each
coordinate matrix is invertible. We would therefore have a faithful representation of degree two
over the commutative ring with identity \(\prod_{g\ne1} R_g\),
contrary to Theorem~\ref{thm:rings}. Thus some
\(1\ne a\in G\) lies in the kernel of every such homomorphism.

For every \(p\), Lemma~\ref{lem:completion} embeds \(G\) in \(\Fp 2\)
with \(x,y\) a free pro-\(p\) basis of the completion. Map this basis
to the first two members of a free pro-\(p\) basis of \(\Fp d\).
The resulting map \(\Fp 2\to\Fp d\) is injective, since killing the
remaining basis elements gives a retraction. Let \(\omega_p\) be the image
of \(a\) under the composite embedding. It is nontrivial. Restricting
any abstract homomorphism \(\Fp d\to\GL_2(R)\) to this copy of \(G\)
shows that it kills \(\omega_p\). The same argument applies to any
nonabelian free pro-\(p\) group, since it contains a copy of \(\Fp 2\).
\end{proof}

The element \(a\in G\) in this proof is independent of \(p\). The
product argument gives no formula for it. In Section~\ref{sec:recursion}
we obtained the explicit word \(w_p\) from \(x_+x_-^{-1}\) by using
continuity. We have not shown that this particular word is killed
by every abstract homomorphism in Corollary~\ref{cor:rings}.

\step{Finite presentability}
The relations \eqref{edge} give a finite presentation of \(H\).
Passing to \(G=H/\bigcap_{n\geq1}\gamma_n H\) leaves open whether
finitely many additional relations suffice. In fact, \(G\) is
finitely presented. As Tursunbaev and Ignatev point out in
\cite[p.~1]{TI}, this holds for every finitely generated parafree
group. Indeed, their Theorem~1.1 gives
\[
 H_2(G;\Z)=0\qquad\text{and}\qquad \operatorname{cd}_{\Z}G\leq2.
\]
By the criterion of Fisher and S\'anchez-Peralta
\cite[Corollary~4.9]{FSP}, a finitely generated parafree group of
cohomological dimension at most two is coherent if and only if its
second integral homology vanishes. Thus \(G\) is coherent, meaning
that every finitely generated subgroup of \(G\) is finitely presented.
Taking the subgroup to be \(G\) itself proves the assertion.
The representation-theoretic arguments above are independent of
this result.

\Needspace{43\baselineskip}
\end{document}